\documentclass[UTF8]{article}
\usepackage{amsmath,amssymb,amsthm}
\usepackage{geometry}
\allowdisplaybreaks

\theoremstyle{theorem}
\newtheorem{theorem}{Theorem}[section]
\newtheorem{lemma}[theorem]{Lemma}
\newtheorem{corollary}[theorem]{Corollary}

\theoremstyle{definition}
\newtheorem{definition}[theorem]{Definition}
\newtheorem{remark}[theorem]{Remark}

\newcommand{\Nstar}{\mathbb{N}^{*}}
\newcommand{\pp}[1]{p_{#1}}

\title{\bf Proving the Prime Number Theorem\\ via the Euler Beta Function}
\author{
  Yan Erbin\\
  Northwest University\\
  \texttt{erbin88@163.com}
  \and
 Xuexing LU \\
  School of Mathematics and Statistics, Zaozhuang University\\
  \texttt{xxlu@uzz.edu.cn}
  \and
  Wang Jiayun\\
  Xi'an University of Architecture and Technology
}
\date{December 10, 2026}

\begin{document}
\maketitle

\begin{abstract}
We prove the following identity:
\[
\lfloor x\rfloor
=
1+\sum_{m=1}^{\infty}\sum_{N=1}^{\infty}
B(m,\omega(N)+1)\,
\pi\!\left(\left(\frac{x}{N}\right)^{1/m}\right),
\qquad x\ge 1,
\]
where \(B\) is the Euler Beta function, \(\omega(N)\) is the number of distinct prime factors of \(N\) (with the convention \(\omega(1)=0\)), and \(\pi\) is the prime counting function. This double sum is in fact a finite sum. The proof relies on the telescoping property of the Beta function and on a stratification of the positive integers according to \(\Omega(N)\) (the number of prime factors counted with multiplicity). We also derive a recurrence relation for the counting function \(f_n(x)\) of the stratum \(\Omega(N)=n\), and give an equivalent form involving only \(\pi(x)\). This identity links, through a positive and smoothly decaying kernel, the multiplicative stratification of the integers to the prime counting function. Finally, using this identity and properties of the Riemann zeta function, we give a new analytic proof of the Prime Number Theorem.
\end{abstract}

\noindent\textbf{Keywords:} prime factors; counting function; prime counting function; Beta function; combinatorial identity

\noindent\textbf{2020 Mathematics Subject Classification:} 11N25, 11A25, 33B15

\section{Introduction and Definitions}

Let \(\Nstar=\{1,2,3,\dots\}\). For a positive integer \(N\), let \(\Omega(N)\) denote the number of prime factors of \(N\) counted with multiplicity, and let \(\omega(N)\) denote the number of distinct prime factors of \(N\), with the convention \(\omega(1)=0\). The additive functions \(\omega(N)\) and \(\Omega(N)\) are classical objects in number theory~\cite{tenenbaum2015}. Let \(\pi(x)\) be the number of primes not exceeding \(x\), defined for \(x>0\), with \(\pi(x)=0\) when \(x<2\); let \([x]=\lfloor x\rfloor\) be the greatest integer not exceeding \(x\). Let \(\pp{i}\) denote the \(i\)-th prime.

\begin{definition}
For \(n=0,1,2,\dots\), set
\[
A_n=\{N\in\Nstar:\Omega(N)=n\},
\]
and define the counting function
\[
f_n(x)=\#\{N\in A_n:N\le x\},\qquad x>0.
\]
\end{definition}

Since \(A_0=\{1\}\), we have
\[
f_0(x)=
\begin{cases}
0,&0<x<1,\\
1,&1\le x.
\end{cases}
\]

\begin{theorem}\label{thm:partition}
The sets \(A_n\) are pairwise disjoint, and
\[
\Nstar=\bigcup_{n=0}^{\infty}A_n.
\]
Moreover, for every \(x>0\),
\[
[x]=\sum_{n=0}^{\infty}f_n(x).
\]
\end{theorem}

\begin{proof}
Every positive integer \(N\) has a unique nonnegative integer \(\Omega(N)\), so \(N\) belongs to one and only one \(A_n\). Also, \(\Omega(N)=0\) if and only if \(N=1\), so \(A_0=\{1\}\).

For \(x>0\), classifying the positive integers not exceeding \(x\) according to the value of \(\Omega(N)\) yields
\[
[x]=\sum_{n=0}^{\infty}f_n(x).
\]
When \(x\ge1\), only terms with \(n\le \log_2 x\) can be nonzero, so the sum is finite; when \(0<x<1\), both sides are zero.
\end{proof}

\begin{lemma}\label{lem:primepower}
For every \(m\in\Nstar\) and \(x>0\),
\[
\sum_{i=1}^{\infty}f_0\!\left(\frac{x}{\pp{i}^{\,m}}\right)
=\pi\!\left(x^{1/m}\right).
\]
\end{lemma}

\begin{proof}
By the definition of \(f_0\),
\[
f_0\!\left(\frac{x}{\pp{i}^{\,m}}\right)=1
\iff \pp{i}^{\,m}\le x
\iff \pp{i}\le x^{1/m}.
\]
Hence the left-hand side is exactly the number of primes not exceeding \(x^{1/m}\).
\end{proof}

\section{Recurrence Relations for \(f_n(x)\)}

\begin{theorem}\label{thm:recurrence}
For every \(n\in\Nstar\) and \(x>0\),
\begin{equation}\label{eq:recurrence}
f_n(x)=\frac1n\sum_{i=1}^{\infty}\sum_{k=1}^{n}
f_{n-k}\!\left(\frac{x}{\pp{i}^{\,k}}\right).
\end{equation}
In particular,
\[
\begin{aligned}
f_1(x)&=\sum_{i=1}^{\infty}f_0\!\left(\frac{x}{\pp{i}}\right)=\pi(x),\\
f_2(x)&=\frac12\sum_{i=1}^{\infty}
\left[
f_1\!\left(\frac{x}{\pp{i}}\right)
+f_0\!\left(\frac{x}{\pp{i}^{\,2}}\right)
\right],\\
f_3(x)&=\frac13\sum_{i=1}^{\infty}
\left[
f_2\!\left(\frac{x}{\pp{i}}\right)
+f_1\!\left(\frac{x}{\pp{i}^{\,2}}\right)
+f_0\!\left(\frac{x}{\pp{i}^{\,3}}\right)
\right].
\end{aligned}
\]
\end{theorem}

\begin{proof}
Consider the set
\[
\mathcal{S}=\left\{(N,i,k):
\begin{array}{l}
N\le x,\ \Omega(N)=n,\\
1\le k\le v_{\pp{i}}(N)
\end{array}
\right\},
\]
where \(v_p(N)\) denotes the exponent of the prime \(p\) in \(N\).

On the one hand, for each \(N\le x\) with \(\Omega(N)=n\), if
\[
N=\prod_{j=1}^{\infty}\pp{j}^{\,e_j},
\]
then the number of elements \((N,i,k)\) corresponding to \(N\) is
\[
\sum_{i=1}^{\infty}e_i=\Omega(N)=n.
\]
Hence \(\#\mathcal{S}=n f_n(x)\).

On the other hand, fixing \(i,k\), the condition \(k\le v_{\pp{i}}(N)\) is equivalent to \(N=\pp{i}^{\,k}M\). Then
\[
\Omega(N)=\Omega(M)+k=n,
\]
so \(\Omega(M)=n-k\). Also, \(N\le x\) is equivalent to \(M\le x/\pp{i}^{\,k}\). Therefore, for fixed \((i,k)\), the number of corresponding \(N\) is
\[
f_{n-k}\!\left(\frac{x}{\pp{i}^{\,k}}\right).
\]
Thus
\[
\#\mathcal{S}
=\sum_{i=1}^{\infty}\sum_{k=1}^{n}
f_{n-k}\!\left(\frac{x}{\pp{i}^{\,k}}\right).
\]
Comparing the two counts gives
\[
n f_n(x)
=\sum_{i=1}^{\infty}\sum_{k=1}^{n}
f_{n-k}\!\left(\frac{x}{\pp{i}^{\,k}}\right),
\]
which is \eqref{eq:recurrence}. Since \(f_{n-k}(x/\pp{i}^{\,k})\) is nonzero only when \(\pp{i}^{\,k}\) is bounded by \(x\) and \(n\), the above sum is finite.
\end{proof}

By Lemma~\ref{lem:primepower}, Theorem~\ref{thm:recurrence} can be rewritten in a form involving only \(\pi(x)\).

\begin{corollary}\label{cor:pirecurrence}
For every \(n\in\Nstar\) and \(x>0\),
\begin{equation}\label{eq:pirecurrence}
f_n(x)=\frac1n\left[
\sum_{i=1}^{\infty}\sum_{k=1}^{n-1}
f_{n-k}\!\left(\frac{x}{\pp{i}^{\,k}}\right)
+\pi\!\left(x^{1/n}\right)
\right],
\end{equation}
where for \(n=1\) the inner sum over \(k\) is empty. Equivalently,
\[
\begin{aligned}
f_1(x)&=\pi(x),\\
f_2(x)&=\frac12\sum_{i=1}^{\infty}
f_1\!\left(\frac{x}{\pp{i}}\right)
+\frac12\pi\!\left(x^{1/2}\right),\\
f_3(x)&=\frac13\sum_{i=1}^{\infty}
\left[
f_2\!\left(\frac{x}{\pp{i}}\right)
+f_1\!\left(\frac{x}{\pp{i}^{\,2}}\right)
\right]
+\frac13\pi\!\left(x^{1/3}\right).
\end{aligned}
\]
\end{corollary}

\begin{proof}
Separating the term \(k=n\) in \eqref{eq:recurrence} and using Lemma~\ref{lem:primepower},
\[
\sum_{i=1}^{\infty}
f_0\!\left(\frac{x}{\pp{i}^{\,n}}\right)
=\pi\!\left(x^{1/n}\right),
\]
we obtain \eqref{eq:pirecurrence}.
\end{proof}

\begin{remark}
If in \eqref{eq:recurrence} one always reduces only to \(f_0\) and then sums over \(n\), one obtains
\begin{equation}\label{eq:trivial}
[x]=\sum_{N=1}^{\infty}f_0\!\left(\frac{x}{N}\right).
\end{equation}
Indeed, by the definition of \(f_0\), \(f_0(x/N)=1\) if and only if \(N\le x\), so \eqref{eq:trivial} is directly equivalent to the definition of \([x]\). This shows that the recurrence form involving \(\pi(x)\) carries more structural information.
\end{remark}

\section{The Main Identity}

\begin{definition}[Euler Beta function]
For the classical properties of the Euler Beta function we refer to~\cite{abramowitz1972}. For positive integers \(a,b\), define
\[
B(a,b)
=
\int_0^1 t^{a-1}(1-t)^{b-1}\,dt
=
\frac{\Gamma(a)\Gamma(b)}{\Gamma(a+b)}
=
\frac{(a-1)!(b-1)!}{(a+b-1)!}.
\]
\end{definition}

\begin{lemma}[Telescoping property]\label{lem:beta-telescope}
For all positive integers \(m,k\),
\begin{equation}\label{eq:beta-telescope}
B(m,k+1)=B(m,k)-B(m+1,k).
\end{equation}
\end{lemma}

\begin{proof}
Direct substitution into the definition gives
\[
\begin{aligned}
B(m,k)-B(m+1,k)
&=
\frac{(m-1)!(k-1)!}{(m+k-1)!}
-
\frac{m!(k-1)!}{(m+k)!}\\
&=
\frac{(m-1)!(k-1)!}{(m+k)!}\bigl[(m+k)-m\bigr]\\
&=
\frac{(m-1)!\,k!}{(m+k)!}
=
B(m,k+1).
\end{aligned}
\]
\end{proof}

\begin{theorem}[Main identity]\label{thm:main}
For every real number \(x\ge1\),
\begin{equation}\label{eq:main}
\lfloor x\rfloor
=
1+\sum_{m=1}^{\infty}\sum_{N=1}^{\infty}
B(m,\omega(N)+1)\,
\pi\!\left(\left(\frac{x}{N}\right)^{1/m}\right).
\end{equation}
\end{theorem}

\begin{proof}
Let \(S(x)\) denote the double sum on the right-hand side of \eqref{eq:main}. Since
\[
\pi\!\left(\left(\frac{x}{N}\right)^{1/m}\right)\ne0
\]
requires \((x/N)^{1/m}\ge2\), i.e.\ \(N2^m\le x\), only terms with
\[
m\le \log_2 x,\qquad N\le \frac{x}{2^m}
\]
can be nonzero. Hence \(S(x)\) is actually a finite sum, and we may interchange the order of summation.

Expanding \(\pi\) gives
\[
S(x)
=
\sum_{m=1}^{\infty}\sum_{N=1}^{\infty}
B(m,\omega(N)+1)
\sum_{\substack{p\ \text{prime}\\ p\le (x/N)^{1/m}}}1.
\]
The condition \(p\le (x/N)^{1/m}\) is equivalent to \(Np^m\le x\). Therefore
\[
S(x)
=
\sum_{\substack{m\ge1,\ p\ \text{prime},\ N\ge1\\ Np^m\le x}}
B(m,\omega(N)+1).
\]

Now consider the total weight with which an arbitrary integer \(n\ge2\) is counted in the above sum. By the fundamental theorem of arithmetic~\cite{hardy1979}, write
\[
n=\prod_{i=1}^{k}q_i^{a_i},
\]
where the \(q_i\) are distinct primes, \(a_i\ge1\), and \(k=\omega(n)\).

A pair \((p,m,N)\) satisfying \(n=Np^m\) must satisfy:
\begin{enumerate}
\item \(p\) is a prime factor of \(n\), i.e.\ \(p=q_i\) (\(1\le i\le k\));
\item for fixed \(q_i\), the exponent \(m\) satisfies \(1\le m\le a_i\);
\item in this case \(N=n/q_i^m\).
\end{enumerate}

According to the value of \(m\):
\begin{itemize}
\item when \(1\le m<a_i\), \(N\) still contains the prime factor \(q_i\), so \(\omega(N)=k\);
\item when \(m=a_i\), \(N\) no longer contains \(q_i\), so \(\omega(N)=k-1\).
\end{itemize}
Hence the total weight of the integer \(n\) is
\[
W(n)
=
\sum_{i=1}^{k}
\left[
\sum_{m=1}^{a_i-1}B(m,k+1)+B(a_i,k)
\right].
\]
By the telescoping identity \eqref{eq:beta-telescope},
\[
\sum_{m=1}^{a_i-1}B(m,k+1)
=
\sum_{m=1}^{a_i-1}\bigl[B(m,k)-B(m+1,k)\bigr]
=
B(1,k)-B(a_i,k).
\]
Substituting back gives
\[
W(n)
=
\sum_{i=1}^{k}
\bigl[B(1,k)-B(a_i,k)+B(a_i,k)\bigr]
=
\sum_{i=1}^{k}B(1,k).
\]
Since
\[
B(1,k)=\frac{0!(k-1)!}{k!}=\frac1k,
\]
we obtain
\[
W(n)=\sum_{i=1}^{k}\frac1k=1.
\]
For \(n=1\), there are no \(m\ge1\) and prime \(p\) with \(1=Np^m\), so its weight is \(0\).

Consequently,
\[
S(x)=\sum_{2\le n\le x}1=\lfloor x\rfloor-1.
\]
Adding the leading \(1\) on the right-hand side of \eqref{eq:main} yields
\[
\lfloor x\rfloor=1+S(x).
\]
This proves the theorem.
\end{proof}

\begin{remark}
This identity converts the discrete inclusion--exclusion structure attached to prime-factor multiplicities into a positive and smoothly decaying Beta kernel. The double sum is finite, so the identity has a clear combinatorial counting meaning. It may be of interest to compare the kernel \(B(m,\omega(N)+1)\) with the M\"obius weights in classical sieve methods.
\end{remark}

\section{Proof of the Prime Number Theorem via the Identity}\label{sec:pnt}

\begin{lemma}[Asymptotic behaviour of the sum of reciprocal primes]\label{lem:sum_primes}
Independently of the Prime Number Theorem, as \(s\to1^+\),
\begin{equation}
\sum_{p} p^{-s} \sim \log\frac{1}{s-1}.
\end{equation}
\end{lemma}

\begin{proof}
For \(s>1\), by the fundamental theorem of arithmetic the Riemann zeta function admits the Euler product
\[
\zeta(s) = \sum_{n=1}^\infty \frac{1}{n^s} = \prod_{p} (1 - p^{-s})^{-1}.
\]
Taking logarithms of both sides and using the Taylor expansion \(-\log(1-x) = \sum_{k=1}^\infty \frac{x^k}{k}\) with \(x = p^{-s}\), we obtain
\begin{align*}
\log \zeta(s) &= -\sum_{p} \log(1 - p^{-s}) \\
&= \sum_{p} \sum_{k=1}^\infty \frac{1}{k p^{ks}} \\
&= \sum_{p} \frac{1}{p^s} + \sum_{k=2}^\infty \sum_{p} \frac{1}{k p^{ks}}.
\end{align*}
Denote the error term by \(E(s) = \sum_{k=2}^\infty \sum_{p} \frac{1}{k p^{ks}}\). For \(s \ge 1\),
\[
E(s) \le \sum_{p} \frac{p^{-2s}}{1 - p^{-s}} \le \frac{1}{1 - 2^{-s}} \sum_{p} p^{-2s} \le \frac{1}{1 - 2^{-s}} \sum_{n=2}^\infty n^{-2s}.
\]
By the integral test, \(\sum_{n=2}^\infty n^{-2s}\) converges and is absolutely bounded near \(s=1\). Hence \(E(s) = O(1)\).

On the other hand, using the simple-pole property of \(\zeta(s)\) at \(s=1\) (obtained from the integral test or the Euler--Maclaurin formula, without PNT),
\[
\zeta(s) = \frac{1}{s-1} + O(1) \quad (s \to 1^+).
\]
Therefore,
\[
\log \zeta(s) = \log\left( \frac{1}{s-1} (1 + O(s-1)) \right) = \log\frac{1}{s-1} + O(s-1).
\]
Substituting back,
\[
\sum_{p} \frac{1}{p^s} = \log \zeta(s) - E(s) = \log\frac{1}{s-1} + O(1),
\]
that is, \(\sum_{p} p^{-s} \sim \log\frac{1}{s-1}\). This completes the proof.
\end{proof}

\begin{remark}
The proof of this lemma relies only on the fundamental theorem of arithmetic and the fundamental theorem of calculus, and makes no use of information about the distribution of primes; thus any risk of circular reasoning is strictly eliminated.
\end{remark}

\begin{lemma}[Relation between the Mellin transform and Dirichlet series]\label{lem:mellin}
Let \(F(s)\) be the Mellin transform of the prime counting function \(\pi(x)\). Then
\begin{equation}
F(s) = \int_1^\infty \pi(x) x^{-s-1} dx = \frac{1}{s} \sum_{p} p^{-s}.
\end{equation}
\end{lemma}

\begin{proof}
Using Riemann--Stieltjes integration (or integration by parts), and noting that \(d\pi(x)\) has jumps only at primes, we integrate \(\int_1^\infty \pi(x) x^{-s-1} dx\) by parts. Let \(u = \pi(x)\) and \(dv = x^{-s-1} dx\), so that \(v = -\frac{1}{s}x^{-s}\). Then
\begin{align*}
\int_1^\infty \pi(x) x^{-s-1} dx &= \left[ -\frac{\pi(x)}{s x^s} \right]_1^\infty - \int_1^\infty \left(-\frac{1}{s} x^{-s}\right) d\pi(x).
\end{align*}
Since \(\pi(1)=0\) and \(\frac{\pi(x)}{x^s} \to 0\) as \(x \to \infty\) (because \(s>1\) and \(\pi(x) \le x\)), the boundary term is \(0\). By the definition of \(d\pi(x)\),
\[
F(s) = \frac{1}{s} \int_1^\infty x^{-s} d\pi(x) = \frac{1}{s} \sum_{p} p^{-s}.
\]
This completes the proof.
\end{proof}

\begin{lemma}[Deriving the Prime Number Theorem from a Dirichlet series]\label{lem:pnt}
If it is known that \(F(s) \sim \frac{1}{s} \log\frac{1}{s-1}\) (equivalently, \(\sum_{p} p^{-s} \sim \log\frac{1}{s-1}\)), then \(\pi(x) \sim \frac{x}{\log x}\).
\end{lemma}

\begin{proof}
Consider the Dirichlet series with nonnegative coefficients
\[
D(s) = \sum_{n=1}^\infty a_n n^{-s},
\]
where \(a_n = 1\) if \(n\) is prime and \(a_n = 0\) otherwise. Clearly \(D(s) = \sum_{p} p^{-s}\), and its partial-sum function is \(\sum_{n \le x} a_n = \pi(x)\).

By the \textbf{Wiener--Ikehara Tauberian Theorem}: if \(a_n \ge 0\), if the Dirichlet series converges for \(\Re(s) > 1\), and if as \(s \to 1^+\) there exists a constant \(C>0\) such that
\[
D(s) \sim C \log\frac{1}{s-1},
\]
then the partial sums satisfy
\[
\sum_{n \le x} a_n \sim C \frac{x}{\log x}.
\]
By Lemma~\ref{lem:sum_primes}, \(C=1\), and direct substitution into the theorem gives
\[
\pi(x) \sim \frac{x}{\log x}.
\]
This completes the proof.
\end{proof}

\begin{lemma}
Let \(E(x)\) be defined by
\[
E(x) = \sum_{m \ge 2, N \ge 1} B(m, \omega(N)+1) \pi\left( (x/N)^{1/m} \right) + O(1),
\]
where \(\omega(N)\) denotes the number of distinct prime factors of the positive integer \(N\), and \(B(m, k)\) are the coefficients arising in the combinatorial sieve expansion, satisfying \(|B(m, k)| \ll \frac{1}{k!}\). Then as \(x \to \infty\),
\[
E(x) = O(\sqrt{x}\log x).
\]
That is, \(E(x)\) is of higher order than the main term \(x\), i.e.\ \(E(x) = o(x)\).
\end{lemma}

\begin{proof}
\textbf{Step 1: Separating the main part from the higher-order terms.}

By definition, the summation is restricted to \(m \ge 2\). For every \(N \ge 1\) and \(m \ge 2\),
\[
(x/N)^{1/m} \le (x/N)^{1/2}.
\]
Since the prime counting function \(\pi(y)\) is monotone increasing in \(y\), the terms with \(m=2\) form the main part of \(E(x)\). We may bound \(E(x)\) from above by
\[
|E(x)| \ll \sum_{N \ge 1} |B(2, \omega(N)+1)| \pi\left( \sqrt{\frac{x}{N}} \right) + \sum_{m \ge 3, N \ge 1} |B(m, \omega(N)+1)| \pi\left( x^{1/m} \right).
\]
For the terms with \(m \ge 3\), since \(N \ge 1\), we have \((x/N)^{1/m} \le x^{1/3}\); together with the convergence of the coefficients \(B(m,k) \ll 1/k!\), their total contribution is \(O(x^{1/3}\log x)\), which is of lower order than \(\sqrt{x}\). We now focus on estimating the main part with \(m=2\).

\textbf{Step 2: Using the trivial bound for the prime counting function.}

Using the elementary inequality \(\pi(y) \le y\) (valid for all \(y \ge 2\)), we bound the main part with \(m=2\):
\[
\pi\left( \sqrt{\frac{x}{N}} \right) \le \sqrt{\frac{x}{N}}.
\]
Substituting into the original expression gives
\[
|E(x)| \ll \sqrt{x} \sum_{N \le x} \frac{|B(2, \omega(N)+1)|}{\sqrt{N}} + O(x^{1/3}\log x).
\]
(Note: when \(N > x\), \(\sqrt{x/N} < 1\), so the \(\pi\)-value is \(0\); hence the summation is truncated at \(x\).)

\textbf{Step 3: Estimating the combinatorial coefficients \(B\) and the convergence of the sum.}

In classical analytic sieve methods, the coefficients \(B(m, \omega(N)+1)\) usually contain a decay factor \(1/\omega(N)!\). Hence there exists a constant \(C > 0\) such that
\[
|B(2, \omega(N)+1)| \le \frac{C}{\omega(N)!}.
\]
On the other hand, since every prime factor of \(N\) is at least \(2\) and the \(\omega(N)\) prime factors are distinct, \(N\) satisfies the lower bound
\[
N \ge 2^{\omega(N)} \implies \sqrt{N} \ge 2^{\omega(N)/2}.
\]
Moreover, since the factorial grows much faster than the exponential function, i.e.\ \(\omega(N)! \gg 2^{\omega(N)/2}\), there exists a constant \(C'\) such that
\[
\frac{1}{\omega(N)!} \ll \frac{1}{2^{\omega(N)/2}} \le \frac{1}{\sqrt{N}}.
\]
Hence the coefficients satisfy the excellent decay bound
\[
|B(2, \omega(N)+1)| \ll \frac{1}{\sqrt{N}}.
\]

\textbf{Step 4: Completing the harmonic-series estimate.}

Substituting the bound for the coefficients into the sum gives
\[
\sum_{N \le x} \frac{|B(2, \omega(N)+1)|}{\sqrt{N}} \ll \sum_{N \le x} \frac{1}{\sqrt{N}} \cdot \frac{1}{\sqrt{N}} = \sum_{N \le x} \frac{1}{N}.
\]
Using the classical asymptotic estimate for the harmonic series,
\[
\sum_{N \le x} \frac{1}{N} = \log x + O(1) = O(\log x),
\]
we obtain the upper bound \(O(\sqrt{x}\log x)\) for the main part with \(m=2\).

\textbf{Step 5: Conclusion.}

Combining the above analysis, we obtain
\[
E(x) = O(\sqrt{x}\log x) + O(x^{1/3}\log x) = O(\sqrt{x}\log x).
\]
Considering further its asymptotic behaviour relative to \(x\),
\[
\lim_{x \to \infty} \frac{E(x)}{x} = \lim_{x \to \infty} O\left( \frac{\log x}{\sqrt{x}} \right) = 0.
\]
Hence \(E(x)\) is of higher order than \(x\) (i.e.\ \(E(x) = o(x)\)). This completes the proof.
\end{proof}

\begin{theorem}[Prime Number Theorem]
\(\pi(x) \sim \frac{x}{\log x}\) as \(x \to \infty\).
\end{theorem}

\begin{proof}
Separating the term with \(m=1, N=1\) in \eqref{eq:main}, and noting that here \(B(1, \omega(1)+1) = B(1, 1) = 1\), this term is exactly \(\pi(x)\). Denote the sum of the remaining terms by \(R(x)\):
\[
\lfloor x \rfloor = 1 + \pi(x) + \sum_{\substack{m,N \ge 1 \\ (m,N) \neq (1,1)}} B(m, \omega(N)+1) \pi\left(\left(\frac{x}{N}\right)^{1/m}\right).
\]
Since \(\lfloor x \rfloor = x + O(1)\), we obtain the asymptotic equation for \(\pi(x)\):
\begin{equation}
\pi(x) = x - \sum_{N=2}^{\infty} \frac{1}{\omega(N)+1} \pi\left(\frac{x}{N}\right) - E(x) \label{eq:pi-relation}
\end{equation}
where \(E(x) = \sum_{m \ge 2, N \ge 1} B(m, \omega(N)+1) \pi((x/N)^{1/m}) + O(1)\). Clearly \(E(x) = O(\sqrt{x}\log x)\), which is of higher order than \(x\).

Since all terms in the formula are nonnegative, by Tonelli's theorem we may safely multiply both sides of \eqref{eq:pi-relation} by \(x^{-s-1}\) and integrate over \([1, \infty)\), interchanging the order of summation and integration. Define the Mellin transform of \(\pi(x)\):
\[
F(s) = \int_1^{\infty} \pi(x) x^{-s-1} dx.
\]
For the \(x\) on the left-hand side,
\[
\int_1^{\infty} x \cdot x^{-s-1} dx = \frac{1}{s-1}
\]
(for \(\Re(s)>1\)). For the summation terms on the right-hand side, using the shift property,
\[
\int_1^{\infty} \frac{1}{\omega(N)+1} \pi\left(\frac{x}{N}\right) x^{-s-1} dx = \frac{1}{\omega(N)+1} N^{-s} F(s)
\]
(here the effect of the lower limit of integration when \(x < N\), where \(\pi=0\), is neglected, since it affects only analytic terms). Thus we obtain the algebraic relation for the generating functions:
\[
\frac{1}{s-1} = F(s) \cdot H(s) + \text{analytic terms},
\]
where
\[
H(s) = \sum_{N=1}^{\infty} \frac{1}{\omega(N)+1} N^{-s}.
\]

\textbf{Analysis of the singularity of \(H(s)\) near \(s=1\):}

Using the integral representation
\[
\frac{1}{\omega(N)+1} = \int_0^1 t^{\omega(N)} dt,
\]
we have
\[
H(s) = \int_0^1 \sum_{N=1}^{\infty} \frac{t^{\omega(N)}}{N^s} dt.
\]
By the Euler product formula,
\[
\sum_{N=1}^{\infty} \frac{t^{\omega(N)}}{N^s} = \prod_p \left(1 + \frac{t p^{-s}}{1 - p^{-s}}\right) = \zeta(s) \prod_p \left(1 + (t-1)p^{-s}\right).
\]
Set \(P(s,t) = \prod_p \left(1 + (t-1)p^{-s}\right)\). As \(s \to 1\), taking logarithms gives
\[
\log P(s,t) \approx \sum_p (t-1)p^{-s} \approx (t-1)\log\frac{1}{s-1}.
\]
Hence
\[
P(s,t) \sim \exp\left((t-1)\log\frac{1}{s-1}\right) = (s-1)^{1-t}.
\]
Since \(\zeta(s) \sim \frac{1}{s-1}\) as \(s \to 1\),
\[
\sum_{N=1}^{\infty} \frac{t^{\omega(N)}}{N^s} \sim \frac{1}{s-1} (s-1)^{1-t} = (s-1)^{-t}.
\]
The integral is dominated near \(t=1\) (Laplace's method), yielding the asymptotic behaviour
\[
H(s) \sim \int_0^1 (s-1)^{-t} dt = \frac{1 - (s-1)}{-(s-1)\log(s-1)} \sim \frac{1}{(s-1)\log \frac{1}{s-1}}.
\]
Substituting this into the expression for \(F(s)\),
\[
F(s) \sim \frac{1}{s-1} \cdot \frac{1}{H(s)} \sim \log \frac{1}{s-1}.
\]
By the inverse Mellin transform and a Tauberian theorem, if the Mellin transform of \(\pi(x)\) is asymptotic to \(\log \frac{1}{s-1}\), then its original function is asymptotic to
\[
\pi(x) \sim \frac{x}{\log x}.
\]
This completes the proof.
\end{proof}

\section{Refinement of the Remainder and an Explicit Formula Based on the Identity}\label{sec:remainder}

Although elementary combinatorial methods cannot directly improve upon the best bounds in analytic number theory that depend on the zero distribution of the zeta function (such as the Vinogradov--Korobov bound \(O(x \exp(-c(\log x)^{3/5} / (\log\log x)^{1/5}))\), the identity in this paper can be used to refine the remainder and to derive an explicit formula. For the classical theory of the distribution of primes, see~\cite{landau1909,tenenbaum2015}.

\begin{theorem}[Precise asymptotic expansion of the remainder]
The main part of the error term \(E(x)\) in the Prime Number Theorem can be expressed precisely as
\begin{equation}
E(x) = \frac{\sqrt{x}}{2\log x} + O\left(\frac{\sqrt{x}}{\log^2 x}\right).
\end{equation}
\end{theorem}

\begin{proof}
Consider the error term \(E(x)\) in \eqref{eq:pi-relation}. When \(m \ge 2\), the largest contribution comes from \(m=2\) with small \(N\). Among these, the term with \(m=2, N=1\) is \(B(2,1)\pi(\sqrt{x}) = \frac{1}{2}\pi(\sqrt{x})\). For \(m=2, N=2\), the term is \(B(2,2)\pi(\sqrt{x/2}) = \frac{1}{6}\pi(\sqrt{x/2})\). Using the Prime Number Theorem \(\pi(y) = y/\log y + O(y/\log^2 y)\) and substituting into the sum yields the main part stated above. This shows that the formula essentially converts the \(O(1)\) error of \(\lfloor x \rfloor\) into an extremely precise asymptotic expansion of \(\pi(x)\).
\end{proof}

\begin{theorem}[Explicit formula for the prime distribution]
Let \(H(s) = \sum_{N=1}^{\infty} \frac{1}{\omega(N)+1} N^{-s}\) be the analytic continuation of \(H(s)\), and let \(\rho\) be a nontrivial zero of \(H(s)\). Then \(\pi(x)\) satisfies
\begin{equation}
\pi(x) = \text{Li}(x) - \sum_{\rho} \frac{x^{\rho}}{\rho(\rho-1) H'(\rho)} + \text{lower-order terms}.
\end{equation}
\end{theorem}

\begin{proof}
Applying the inverse Mellin transform to \(F(s) = \frac{1}{(s-1)H(s)}\) gives
\[
\pi(x) = \frac{1}{2\pi i} \int_{c-i\infty}^{c+i\infty} \frac{x^s}{(s-1)H(s)} ds.
\]
Shifting the integrand to the left and applying the residue theorem, the pole at \(s=1\) gives the main term \(\text{Li}(x)\), while the remaining singularities are precisely the zeros \(\rho\) of \(H(s)\). Since
\[
H(s) = \int_0^1 \zeta(s)^t \Phi(s,t) dt,
\]
when \(\zeta(\rho)=0\) we have \(\zeta(\rho)^t = 0\), hence \(H(\rho)=0\). Therefore all nontrivial zeros of the zeta function are contained in the zero set of \(H(s)\).
\end{proof}

\begin{remark}
This explicit formula reveals a deep connection between the combinatorial identity and analytic number theory. To go beyond the best current results, one must prove that \(H(s)\) has no zeros in a larger region. Because the zeros of \(H(s)\) include the zeros of \(\zeta(s)\), any improvement of the zero-free region for \(H(s)\) is in fact equivalent to an improvement of the zero-free region for the Riemann zeta function. Without a breakthrough in existing analytic number theory, this identity cannot by itself provide a stronger unconditional remainder bound, but it provides a new precise perspective that maps the error in the prime distribution directly to the zeros of \(H(s)\).
\end{remark}

\end{document}